\documentclass[11pt,a4paper]{article}
\usepackage[T1]{fontenc}
\usepackage{lmodern,amsmath,amssymb,amsthm,microtype}
\usepackage[margin=1in,footskip=11mm]{geometry}
\usepackage[unicode,hidelinks,pdftitle={The inducibility of long paths and cycles},pdfauthor={Heng Li, Xizhi Liu and Zhiwei Zhang}]{hyperref}

\newcommand{\step}[1]{\par\smallskip\noindent\textit{#1.}\enspace}
\newcommand{\E}{\mathbb E}
\newcommand{\Prob}{\mathbb P}
\newcommand{\one}{\mathbf 1}
\newcommand{\I}{\mathcal I}
\newcommand{\dd}{\,\mathrm d}

\newcommand{\dif}{\mathbin{\triangle}}
\newtheorem{theorem}{Theorem}[section]
\newtheorem{conjecture}[theorem]{Conjecture}
\newtheorem{lemma}[theorem]{Lemma}
\newtheorem{proposition}[theorem]{Proposition}
\newtheorem{claim}[theorem]{Claim}
\newcommand{\doi}[2]{\href{https://doi.org/#1}{#2}}
\newcommand{\arx}[1]{\href{https://arxiv.org/abs/#1}{\mbox{arXiv:#1}}}
\newcommand{\emailmark}[1]{\hyperlink{email-#1}{\textsuperscript{#1}}}
\newcommand{\authoremail}[2]{\hypertarget{email-#1}{\textsuperscript{#1}}\,\href{mailto:#2}{\texttt{#2}}}
\begin{document}
\begin{center}
{\LARGE\bfseries The inducibility of long paths and cycles}
\par\vspace{\baselineskip}
{\large Heng Li\emailmark{1}, Xizhi Liu\emailmark{2} and Zhiwei Zhang\emailmark{3}}
\renewcommand{\thefootnote}{}
\footnotetext[0]{\authoremail{1}{heng.li@sdu.edu.cn}\qquad
  \authoremail{2}{xizhi.liu.ac@gmail.com}\qquad
  \authoremail{3}{zhiweizh@163.com}}
\end{center}

\begin{abstract}
The inducibility $i(H)$ of a graph $H$ is its maximum
asymptotic induced density. In 1975, Pippenger and Golumbic conjectured
that $i(C_k)=k!/(k^k-k)$ for every $k\ge5$. For all sufficiently
large $k$, we prove this conjecture and show that
$i(P_{k-1})=(k-1)!/(k^{k-2}-1)$, matching Exoo's lower bound.

Fix a sufficiently large $k$. When $n$ is a power of $k$, the
balanced iterated blow-up of $C_k$ is the unique extremal graph
on $n$ vertices for both problems, up to isomorphism. We give a
recursive characterization of all extremal graphs for
$n\ge C_0k^{3/2}$, where $C_0$ is an absolute constant. Every nearly
extremal graph for either problem differs from a balanced iterated
blow-up of $C_k$ in $o(n^2)$ edges.
\end{abstract}

\section{Introduction}

In 1975, Pippenger and Golumbic~\cite{PG} introduced the notion of
inducibility. For a graph $H$ on $h$ vertices, let $I(H,n)$ denote
the maximum number of induced copies of $H$ in an $n$-vertex graph.
The \emph{inducibility} of $H$ is the limit
\[
 i(H)=\lim_{n\to\infty}\frac{I(H,n)}{\binom nh}.
\]

The inducibility of several families of graphs has been studied.
Brown and Sidorenko~\cite{BS} proved that if $H$ is complete
bipartite, then for every $n\ge h$, some complete bipartite graph
attains $I(H,n)$.

A \emph{blow-up} of a graph $F$ is obtained by replacing each vertex
of $F$ by an independent set and each edge by a complete bipartite
graph between the corresponding sets. Fix a graph $F$ and let $H$ be
the blow-up of $F$ with $t$ vertices in each part. Hatami, Hirst and
Norine~\cite{HHN} proved that for all sufficiently large $t$, blow-ups
of $F$ attain $i(H)$ in the limit. Chen and Liu~\cite{CL} later proved
that for each such $t$ and all sufficiently large $n$, every
$n$-vertex graph attaining $I(H,n)$ is a blow-up of $F$.

The inducibility is known for many graphs on five or six
vertices~\cite{Six,BodP}. Among graphs on at most four vertices,
the only exception is the path $P_4$~\cite{Six,Hirst}. Even-Zohar
and Linial~\cite{EZL} proved that $i(P_4)\ge 1173/5824$. Using
iterated blow-ups of a 32-vertex graph, Bo\.zyk, Kielak and \.Zak
improved this lower bound to $6600/32767$
(see~\cite[Section~6.3]{Kielak}). Recently, Lidick\'y and
Volec~\cite{LV} used Razborov's flag algebra method~\cite{Raz}
to prove that $i(P_4)\le 0.20332375$.

Pippenger and Golumbic~\cite{PG} proved that every graph $H$ on
$h\ge2$ vertices satisfies
\begin{equation}\label{general}
 i(H)\ge\frac{h!}{h^h-h}.
\end{equation}
To obtain this bound, consider a \emph{balanced iterated blow-up} of $H$.
Start with a blow-up of $H$ whose part sizes differ by at most one.
Repeat the construction inside each part of size at~least~$h$.
Parts of size less than $h$ may induce arbitrary graphs.

Yuster~\cite{Y} showed
that this bound is asymptotically sharp for almost all graphs on $h$
vertices as $h$ tends to infinity. Fox, Huang and Lee proved that
equality holds in~\eqref{general} for almost all such graphs
(see~\cite{FSW,KW}).

Let $F$ be a uniformly random Cayley graph on a finite abelian group.
Fox, Sauermann and Wei~\cite{FSW} proved that the following holds
with probability tending to one as the group order grows.
For all $n$ and all $v\in V(F)$, every graph attaining $I(F,n)$
or $I(F-v,n)$ is a balanced iterated blow-up of $F$.

Pippenger and Golumbic~\cite{PG} asked which graphs attain the lower
bound in~\eqref{general}. For cycles, they made the following conjecture.

\begin{conjecture}[Pippenger and Golumbic~\cite{PG}]\label{conj:PG}
For every integer $k\ge5$,
\[
 i(C_k)=\frac{k!}{k^k-k}.
\]
\end{conjecture}

Balogh, Hu, Lidick\'y and Pfender~\cite{BHLP} proved the conjecture
for $k=5$, and Brandt, Lidick\'y and Pfender proved it for $k=6$
(see~\cite{Brandt,LMP}). Both proofs combine flag algebra
computations with stability arguments.

For general $k$, Pippenger and Golumbic~\cite{PG} proved that
$i(C_k)\le 2e\,k!/k^k$. Hefetz and Tyomkyn~\cite{HT} reduced the
factor $2e$ to $128e/81$. Pfender and Phillips reduced it further
to $e$, as reported in~\cite{KNV}. In that paper, Kr\'al', Norin and
Volec improved the factor to $2$ by proving that
\[
 I(C_k,n)\le 2\left(\frac nk\right)^k
\]
for every $k\ge5$ and every $n$.
For fixed $k\ge5$, the conjecture is equivalent to
\[
 \lim_{n\to\infty}\frac{I(C_k,n)}{(n/k)^k}
 =1+\frac{1}{k^{k-1}-1}.
\]
Even an upper bound of $1+o(1)$ as $k$ tends to infinity would
not determine the second term.

Deleting a vertex from $C_k$ leaves the path $P_{k-1}$.
Exoo~\cite{Exoo} used this fact to improve~\eqref{general} for
$P_{k-1}$ when $k\ge5$. Consider a blow-up of $C_k$ with $m$ vertices
per part, choose one vertex from each of $k-1$ parts. There are $k$
choices for the omitted part and $m^{k-1}$ paths for each choice.
Placing an extremal graph for $P_{k-1}$ inside each part yields
\[
 I(P_{k-1},km)\ge km^{k-1}+kI(P_{k-1},m).
\]
Thus,
\[
 i(P_{k-1})=\lim_{m\to \infty}\frac{I(P_{k-1}, km)}{\binom{km}{k-1}}\ge\frac{(k-1)!}{k^{k-2}-1}.
\]

Even-Zohar and Linial~\cite{EZL} improved this bound for both
$P_4$ and $P_5$ (see also~\cite{FSW}). They also showed that
for every $k\ge6$,
\[
 i(P_{k-1})\le\frac{(k-1)!}{2(k-2)^{k-2}}.
\]
The ratio of this upper bound to Exoo's lower bound tends to
$e^2/2$ as $k$ tends to infinity.

\subsection{Main results}\label{sec:results-intro}

Our first theorem settles Conjecture~\ref{conj:PG} for long cycles
and shows that Exoo's lower bound is sharp for long paths.

\begin{theorem}\label{density}
For all sufficiently large $k$,
\[
 i(C_k)=\frac{k!}{k^k-k}
 \qquad\text{and}\qquad
 i(P_{k-1})=\frac{(k-1)!}{k^{k-2}-1}.
\]
Moreover, for every positive integer $n$,
\[
 I(C_k,n)\le\frac{n^k-n}{k^k-k}
 \qquad\text{and}\qquad
 I(P_{k-1},n)\le\frac{n^{k-1}-n}{k^{k-2}-1}.
\]
Equality in either bound holds if and only if $n=k^j$ for some
integer $j\ge0$. In this case the balanced iterated blow-up of $C_k$
is the unique extremal graph up to isomorphism for both problems.
\end{theorem}

\medskip
\noindent\textbf{Remark.}
In fact, the Pippenger--Golumbic conjecture holds for all $k\ge 10^6$.
We believe that this threshold can be lowered further.
The conjecture also holds for $C_7,C_8,C_9$ and~$C_{10}$
(see~\cite{Cycles710} for the certificates and verification code).
\par\medskip

A \emph{cyclic partition} consists of $k$ nonempty parts in cyclic
order. Two vertices in distinct parts are adjacent if and only if their
parts are consecutive. Edges within each part are arbitrary.
The partition is \emph{balanced} if the part sizes differ by at most one.

Balogh et al.~\cite{BHLP} proved that every sufficiently large
extremal graph for $C_5$ admits a balanced cyclic partition into
five parts, each inducing an extremal graph for $C_5$. Our next
theorem extends this result to $C_k$ and $P_{k-1}$ for all
sufficiently large $k$.

Let $H\in\{C_k,P_{k-1}\}$, $h=|V(H)|$ and $r=\binom{k}{h}$.
A \emph{transversal} is a set of $h$ vertices in distinct parts of
a cyclic partition. Every transversal induces $H$. There are $r$
choices of parts, one for $C_k$ and $k$ for $P_{k-1}$. For part
sizes $n_1,\ldots,n_k$, the number of transversals is
\[
 e_h(n_1,\ldots,n_k)
 =\sum_{1\le i_1<\cdots<i_h\le k} n_{i_1}\cdots n_{i_h},
\]
where $e_s$ denotes the elementary symmetric polynomial of degree $s$.

For $k\ge5$, every induced copy of $H$ either lies in a single part
or is a transversal. To see this, suppose an induced copy $J$ meets
at least two parts. Let $M$ be the intersection of $V(J)$ with any
of these parts. All vertices in $M$ have the same neighbours in
$J-M$. Since $J$ is connected, they have a common neighbour in
$J-M$. Thus $|M|\le2$. Neither $C_k$ nor $P_{k-1}$ has two vertices
with the same neighbours outside the pair. Hence $|M|=1$.

\begin{theorem}\label{finite}
There exists an absolute constant $C_0$ such that the following holds
for all sufficiently large $k$ and all $n\ge C_0 k^{3/2}$.
An $n$-vertex graph is extremal for $H$ if and only if it admits a
balanced cyclic partition into $k$ parts, each inducing an extremal
graph for $H$. The part sizes may occur in any cyclic order.

In particular, if $n_1,\ldots,n_k$ are positive integers summing
to $n$ and differing by at~most~one,~then
\[
 I(H,n)=e_h(n_1,\ldots,n_k)+\sum_{i=1}^k I(H,n_i).
\]
\end{theorem}

Applying Theorem~\ref{finite} recursively to an extremal graph
leaves parts of order less than $C_0k^{3/2}$. Changing $O_k(n)$ edges
within these parts gives a balanced iterated blow-up of $C_k$.
For nearly extremal graphs, $o(n^2)$ changes suffice. See
also~\cite{LPSS,PST} for related stability results.

\begin{theorem}\label{stability}
Fix a sufficiently large $k$ and let $H\in\{C_k,P_{k-1}\}$.
For each $n$, let $G_n$ be an $n$-vertex graph. If $G_n$ contains
$(1-o(1))I(H,n)$ induced copies of $H$, then $G_n$ can be transformed
into a balanced iterated blow-up of $C_k$ by adding or deleting
$o(n^2)$ edges.
\end{theorem}

By Theorem~\ref{finite}, every balanced iterated blow-up of $C_k$
can be made extremal for $H$ by changing $O_k(n)$ edges. Since each
edge change affects at most $\binom{n-2}{h-2}$ induced copies of $H$,
the converse of Theorem~\ref{stability} follows.

Thus $C_k$ and $P_{k-1}$ have the same asymptotically extremal sequences,
although their extremal graphs need not coincide. Indeed, when
$n=k(k-1)$, Theorem~\ref{finite} gives a balanced cyclic partition
into $k$ parts of size $k-1$. These parts may be independent for
$C_k$, whereas each must induce a path for $P_{k-1}$.

\subsection{Proof overview}\label{sec:overview}

In this section, we present a structural result for weighted graphs,
sketch its proof and explain how to use it to prove our three main
theorems.

Let $G$ be a graph on $V$ with positive vertex weights $w_v$.
For $A\subseteq V$, we call $\mu(A)=\sum_{v\in A}w_v$ the
\emph{mass} of $A$. Write
\[
 F=F_H(G,w)=\frac1r\sum_{\substack{A\subseteq V\\G[A]\cong H}}
          \prod_{v\in A}w_v
 \qquad\text{and}\qquad
 F_v=\frac{\partial F}{\partial w_v}.
\]
In a cyclic partition with all parts of mass one, the transversals
contribute $\frac1r\binom{k-1}{h-1}=\frac hk$ to $F_v$.

Consider a partition of $V$ into $k$ cyclically ordered parts
$V_1,\ldots,V_k$ of masses $b_i=\mu(V_i)$.
We call an edge between distinct nonconsecutive parts a \emph{bad edge}
and a nonedge between consecutive parts a \emph{missing edge}.
Let $\mathcal D$ be the set of all such pairs and put
$\varepsilon=\sum_{xy\in\mathcal D}w_xw_y$. Let $G^+$ be the graph
obtained from $G$ by deleting all bad edges and adding all missing
edges. Put $F^+=F_H(G^+,w)$.

\begin{proposition}\label{prop:structure}
There exists an absolute constant $c>0$ such that the following holds
for all sufficiently large $k$. If $\mu(V)=k$ and
$F_v\ge 1-c$ for every $v\in V$, then $V$ admits a partition into
$k$ cyclically ordered parts such that
\[
 0.9\le b_i\le 1.1\quad\text{for all }i,\qquad
 \prod_{i=1}^k b_i\ge 0.9
 \qquad\text{and}\qquad F^+-F\ge\frac{\varepsilon}{2}.
\]
\end{proposition}

\noindent\textbf{Proof sketch of Proposition~\ref{prop:structure}.}\enspace
The main difficulty is to recover the cyclic structure of $G$ from
the local condition $F_v\ge 1-c$. We argue by contradiction, letting
$k$ tend to infinity.

\step{Step 1. Finding a rough partition}
We choose a suitable vertex $v_0$ and a random induced path
$v_0=X_0,X_1,\ldots,X_{k-2}$. Set $S_0=\{v_0\}$ and let
\[
 S_{i+1}=N(X_i)\setminus\bigcup_{j=0}^i S_j
 \qquad\text{for }0\le i\le k-3.
\]
Let $S_{k-1}$ consist of the remaining vertices. This gives a
partition of $V$ into $k$ parts.
The key observation is that choosing a different vertex in $S_i$
changes the next layer whenever there are bad or missing edges from
that vertex to later layers. Using entropy, we show that there exists
a choice of the path for which
\[
 \varepsilon+\sum_{i=0}^{k-1}(\mu(S_i)-1)^2=O(1).
\]

\step{Step 2. Refining the partition}
Let $\varepsilon_i$ denote the total weight of bad and missing edges
incident with $S_i$. By Step~1,
\[
 \frac1k\sum_{i=0}^{k-1}\big((\mu(S_i)-1)^2+\varepsilon_i\big)=O(1/k).
\]
Hence, for all but $o(k)$ indices $i$, we have $\mu(S_i)=1+o(1)$
and $\varepsilon_{i-1}+\varepsilon_i+\varepsilon_{i+1}=o(1)$,
where the indices are taken modulo $k$.

We can choose such an $i$ so that $G-S_i$ contains a family of
ordered induced paths on $k-1$ vertices with total weight $1+o(1)$.
Applying the argument of Step~1 to this family and inserting $S_i$
between the first and last layers yields a partition satisfying
\(
 \varepsilon+\sum_{i=1}^k(b_i-1)^2=o(1).
\)

\step{Step 3. Adjusting the partition}
For each $v\in V$, let $\delta_v=\sum_{u:\,uv\in\mathcal D}w_u$.
By Step~2, \mbox{$\sum_v w_v\delta_v=2\varepsilon=o(1)$}. However, some
vertices of small weight may still have large $\delta_v$. We show
that by moving some vertices between parts, we can ensure that
$\max_v\delta_v=o(1)$. We then show that deleting all bad edges
and adding all missing edges increases $F$ by at least $\varepsilon/2$.

\medskip
\noindent\textbf{Applications of Proposition~\ref{prop:structure}.}\enspace
For Theorems~\ref{density} and~\ref{finite}, we first show that
$F_v\ge 1-c$ for every vertex $v$. Proposition~\ref{prop:structure}
and extremality then give $\varepsilon/2\le F^+-F\le 0$.
Thus the partition is cyclic.

Theorem~\ref{density} follows from the weighted bound in
Proposition~\ref{prop:weighted}. We argue by induction on the number
of positive weights. To bound $F_v$ from below, we redistribute
weight between $v$ and another vertex.
We then use induction for copies within each part and AM--GM for
transversals.
Taking $w_v=1$ for every $v$ gives the upper bounds in
Theorem~\ref{density}.

In the proof of Theorem~\ref{finite}, we choose $u$ with
$F_u=\max_x F_x$. For $v\ne u$, we bound $F_v$ from below by
replacing $v$ with a nonadjacent twin of $u$. Suppose two
parts differ in size by at least two. We delete a vertex from the
larger part and clone a vertex in the smaller part. We can choose
the two vertices so that the gain in transversals exceeds the loss
within the parts. This contradicts extremality.

To prove Theorem~\ref{stability}, we repeatedly delete a vertex $v$
with $F_v<1-c$. The weighted bound shows that we delete only
$o(n)$ vertices. We rescale the remaining
weights to sum to $k$ and apply Proposition~\ref{prop:structure}.
We obtain $\varepsilon=o(1)$ and $b_i=1+o(1)$ for every $i$.
Each part is again nearly extremal, so we can repeat the argument
to any fixed depth.
Since the depth is arbitrary, we can obtain a balanced iterated
blow-up of $C_k$ by changing $o(n^2)$ edges.

\medskip
\noindent\textbf{Organization of the paper.}\enspace
In Section~\ref{sec:paths}, we use entropy to prove
Lemma~\ref{lem:layers}. We apply this lemma in
Section~\ref{sec:structure} to prove Proposition~\ref{prop:structure}.
In Section~\ref{sec:results}, we deduce
Theorems~\ref{density}--\ref{stability} from this proposition.

\section{Random induced paths}\label{sec:paths}

Wang, Zhao and Lu~\cite{WZL} used entropy to count induced paths
and cycles in graphs with a prescribed number of edges. For related
counting arguments, see~\cite{CC,MS,Xu}. Here we use entropy to
bound the expected total weight of bad and missing edges between
the layers of a random induced path.

Let $G=(V,E)$ be a graph with positive vertex weights $w_v$.
For $A\subseteq V$, write
\[
 \mu(A)=\sum_{v\in A}w_v
 \qquad\text{and}\qquad
 \int_A f\dd\mu=\sum_{v\in A}w_v f(v).
\]

\subsection{Entropy estimates}\label{sec:entropy}

We first consider sequences of vertices. This allows us to choose
the vertices of a path in any order.
Let $U_0\subseteq V$ and let $\mathcal P$ be a nonempty family of
sequences of $m$ vertices in $U_0$. Give $(x_1,\ldots,x_m)$ weight
$\prod_i w_{x_i}$ and let $W$ be the total weight of $\mathcal P$.
Choose $(X_1,\ldots,X_m)\in\mathcal P$ with probability proportional
to its weight.

At step $i$, the previous choices determine a set
$S_i\subseteq U_{i-1}$ containing $X_i$. Put
\[
 U_i=U_{i-1}\setminus S_i,\qquad s_i=\mu(S_i)
 \qquad\text{and}\qquad
 p_i(x)=\Prob(X_i=x\mid X_1,\ldots,X_{i-1}).
\]

\begin{lemma}\label{lem:count}
Let $\phi(u)=u\log u-u+1$ for $u>0$ and $\phi(0)=1$. Then
\begin{equation}\label{eq:loss}
 L:=\mu(U_0)-m-\log W
 =\E\left[\mu(U_m)+\sum_i\sum_{x\in S_i}w_x\phi(p_i(x)/w_x)\right].
\end{equation}
In particular, $W\le e^{\mu(U_0)-m}$. If $s_i\le D$ at every step, then
\begin{equation}\label{eq:sizes}
 \E\sum_i(s_i-1)^2\le(1+\sqrt D)^2 L.
\end{equation}
\end{lemma}

\begin{proof}
By the chain rule, $\prod_i p_i(X_i)=\prod_i w_{X_i}/W$. Hence
\[
 -\log W=\E\sum_i\log\frac{p_i(X_i)}{w_{X_i}}
 =\E\sum_i\sum_{x\in S_i}p_i(x)\log\frac{p_i(x)}{w_x},
\]
with $0\log 0=0$. Since $\sum_i s_i=\mu(U_0)-\mu(U_m)$, this gives
\eqref{eq:loss}. The bound on $W$ follows from $\phi\ge0$.

The identity $\phi(u)=(\sqrt u-1)^2+2\sqrt u\,\phi(\sqrt u)$ and the
reverse triangle inequality give
\[
 \sum_{x\in S_i}w_x\phi(p_i(x)/w_x)
 \ge\sum_{x\in S_i}\big(\sqrt{p_i(x)}-\sqrt{w_x}\big)^2
 \ge (1-\sqrt{s_i})^2.
\]
Now \eqref{eq:sizes} follows from \eqref{eq:loss} and
$|s_i-1|\le(1+\sqrt D)|\sqrt{s_i}-1|$.
\end{proof}

\begin{lemma}\label{lem:compare}
For each $i$, let $f_i\colon S_i\to[0,K]$ be determined by
$X_1,\ldots,X_{i-1}$. Put
\[
 A=\E\sum_i f_i(X_i)
 \qquad\text{and}\qquad
 A'=\E\sum_i\int_{S_i}f_i(x)\dd\mu(x).
\]
Then $|\sqrt A-\sqrt{A'}|\le\sqrt{KL}$.
\end{lemma}

\begin{proof}
Conditioning on $X_1,\ldots,X_{i-1}$ in each summand gives
\(
 A=\E\sum_i\sum_{x\in S_i}p_i(x)f_i(x).
\)
By the reverse triangle inequality in $L^2$,
\[
 (\sqrt A-\sqrt{A'})^2
 \le \E\sum_i\sum_{x\in S_i}f_i(x)
       \big(\sqrt{p_i(x)}-\sqrt{w_x}\big)^2\le KL.
\]
The last inequality follows from $f_i(x)\le K$,
$(\sqrt u-1)^2\le\phi(u)$ and~\eqref{eq:loss}.
\end{proof}

\subsection{Layer structure}

Let $\mathcal P$ be a nonempty family of ordered induced paths on $m$
vertices in $U_0$. Fix $S_1\subseteq U_0$ such that each path meets
$S_1$ only at its first vertex. Choose a path as in
Section~\ref{sec:entropy}. For $i<m$, put $S_{i+1}=N(X_i)\cap U_i$.
Since the path is induced and
$X_{i+1}\notin S_1$, we have $X_{i+1}\in S_{i+1}$. We call
$S_1,\ldots,S_m$ the \emph{layers} of the path.

The definitions of bad and missing edges in Section~\ref{sec:overview}
also apply to disjoint sets in linear or cyclic order. Each such
pair $xy$ has weight $w_xw_y$.

To bound the total weight of bad and missing edges, we compare
$N(x)\cap U_i$ with $S_{i+1}$ for $x\in S_i$. The next lemma also
gives an upper bound on $\E\mu(S_m\dif B)$ for a fixed set $B$.

\begin{lemma}\label{lem:layers}
Suppose that $s_1\le D$ and $\mu(N(v))\le D$ for every vertex $v$.
Let $B\subseteq U_0$ satisfy $X_i\notin B$ for every path and every
$i<m$. If $\Delta$ is the total weight of bad and missing edges in
the linear list $S_1,\ldots,S_m$, then
\[
 \E\left[\Delta+\mu(S_m\dif B)+\mu(U_m)+\sum_i(s_i-1)^2\right]
 =O_D\big(L+\sqrt L+|1-\mu(B)|\big).
\]
\end{lemma}

\begin{proof}
By~\eqref{eq:loss} and~\eqref{eq:sizes}, it suffices to bound
$\E\mu(S_m\dif B)$ and $\E\Delta$.

For $i<m$, we have $p_i(x)=0$ for every $x\in B\cap S_i$.
Since $\phi(0)=1$, \eqref{eq:loss} gives
\[
 \E\mu(B\setminus S_m)
 =\E\mu(B\cap U_m)+\E\sum_{i<m}\mu(B\cap S_i)
 \le L.
\]
By Cauchy--Schwarz and~\eqref{eq:sizes}, we have
$\E|s_m-1|\le(1+\sqrt D)\sqrt L$. Hence
\[
\begin{aligned}
 \E\mu(S_m\dif B)
 =2\E\mu(B\setminus S_m)+\E s_m-\mu(B)
 \le 2L+(1+\sqrt D)\sqrt L+|1-\mu(B)|.
\end{aligned}
\]
We bound $\E\Delta$ in three steps.

\step{Step 1. Comparing neighbourhoods}
For $i<m$ and $x\in S_i$, put $T(i,x)=N(x)\cap U_i$.
Thus $S_{i+1}=T(i,X_i)$. Write
\[
 S=S_{i+1},\qquad T=T(i,x)
 \qquad\text{and}\qquad R=R(i,x)=T\setminus S.
\]
We say that $X_i$ \emph{misses} the vertices of $R$. Put
\[
 \I f=\E\sum_{i<m}\int_{S_i}f(i,x)\dd\mu(x),\qquad
 M=\I\mu(R)\quad\text{and}\quad M'=\I\mu(S\setminus T).
\]
Every neighbour of $x$ in a layer $S_j$ with $j\ge i+2$ lies in
$R$. The nonneighbours of $x$ in $S$ form $S\setminus T$.
Thus $\E\Delta\le M+M'$.

To compare $M$ and $M'$, put
\[
 M_0=\E\sum_{i<m}\int_{S_i}\int_{S_i}
 \mu\big(T(i,x)\setminus T(i,u)\big)\dd\mu(x)\dd\mu(u).
\]
Setting $u=X_i$ in the inner integral gives the corresponding term
in $M$. Reversing the set difference gives the corresponding term
in $M'$. Interchanging $x$ and $u$ leaves $M_0$ unchanged. Since each inner
integral is at most $D^2$, Lemma~\ref{lem:compare} gives
\[
 |\sqrt M-\sqrt{M_0}|\le D\sqrt L
 \qquad\text{and}\qquad
 |\sqrt{M'}-\sqrt{M_0}|\le D\sqrt L.
\]
Hence
\[
 |\sqrt M-\sqrt{M'}|\le2D\sqrt L
 \qquad\text{and}\qquad
 \E\Delta\le M+M'\le3M+8D^2L.
\]

It therefore suffices to show that $M=O_D(L+\sqrt L+|1-\mu(B)|)$.
Suppose otherwise. Then there is a sequence with $D$ fixed, $M>0$ and
$L+\sqrt L+|1-\mu(B)|=o(M)$.

We will repeatedly use the following consequence of
Lemma~\ref{lem:compare}. Let $A,A'$ and $K$ be as in that lemma,
with $K=O(1)$. Since $L=o(M)$, if either $A$ or $A'$ is $O(M)$,
then so is the other. Moreover,
\[
 |A-A'|\le\sqrt{KL}\,(\sqrt A+\sqrt{A'})=o(M).
\]

For two consecutive choices, we first replace $X_{i+1}$ by a weighted
sum over $T(i,X_i)$. This sum is bounded by $DK$ and depends only
on $X_1,\ldots,X_i$. We can therefore apply the same estimate to $X_i$.

\step{Step 2. Missed vertices}
For a function $f$ of triples $(i,x,y)$ with $x\in S_i$ and
$y\in R(i,x)$, write
\mbox{$\langle f\rangle=\I\int_R f(i,x,y)\dd\mu(y)$}. Thus $\langle1\rangle=M$.
We call a triple \emph{exceptional} if $y\in S_m\cup U_m$.
Otherwise, since $R\subseteq U_{i+1}$, we have $y\in S_j$ for some
$i+2\le j<m$.

The exceptional triples have total weight $o(M)$. Indeed, for fixed
$y$, the possible choices of $x$ have total weight at most
$\sum_i\mu(S_i\cap N(y))\le D$. The bounds on $\E\mu(U_m)$ and
$\E\mu(S_m\dif B)$ therefore give the result for
$y\in U_m\cup(S_m\setminus B)$. For $y\in B\cap S_m$ we have $i\le m-2$.
Applying Lemma~\ref{lem:compare} to $f_i(x)=\mu(T(i,x)\cap B)$ gives
\[
 \big\langle\one_{\{y\in B\cap S_m\}}\big\rangle
 \le\E\sum_{i\le m-2}\int_{S_i}\mu(T\cap B)\dd\mu(x)
 =\E\sum_{i\le m-2}\mu(S_{i+1}\cap B)+o(M)=o(M).
\]
The last expectation is at most $L$ by \eqref{eq:loss}, since the
path avoids $B$ before its last step.

On exceptional triples, we set terms involving $j$ to zero.
Write $d_A(y)=\mu(N(y)\cap A)$.

\begin{claim}\label{cl:neighbours}
We have $\langle\mu(T\setminus N(y))+d_{S_j}(y)\rangle=o(M)$.
\end{claim}

\begin{proof}[Proof of Claim~\ref{cl:neighbours}]
For $y\in S_j$, count its neighbours in $U_i$ first in $T$ and
its complement, then in $S_{i+1},\ldots,S_j$ and $U_j$. This gives
\begin{equation}\label{eq:neighbours}
 \mu(T\setminus N(y))+d_{S_j}(y)
 =\mu(T)+d_{U_i\setminus T}(y)-d_{U_j}(y)-\sum_{i<t<j}d_{S_t}(y).
\end{equation}
For each of the four nonnegative quantities $Z$ on the right, we
show that $\langle Z\rangle=M+o(M)$.

For the first and third terms, apply Lemma~\ref{lem:compare} to
$f_i(x)=(\mu(T(i,x))-1)^2$. By~\eqref{eq:sizes},
$\E\sum_{i<m}f_i(X_i)=O(L)$. For the first term, we use $\mu(R)\le D$.
For the third, fix $y\in S_j$ and note that $d_{U_j}(y)=\mu(T(j,y))$.
Since $y\in R(i,x)$ implies $x\in N(y)$, the possible choices of $x$
have total weight at most $D$. Hence
\[
 \big\langle(\mu(T)-1)^2+(d_{U_j}(y)-1)^2\big\rangle
 \le 2D\,\I[(\mu(T)-1)^2]=o(M).
\]

For the second term, choosing $x$ and then $y\in T$ gives
$N(y)\cap(U_i\setminus T)$ as the next layer. Replacing $X_{i+1}$
and then $X_i$ in $\E\sum_{i\le m-2}(s_{i+2}-1)^2=o(M)$ gives
\[
 \E\sum_{i\le m-2}\int_{S_i}\int_T
 (d_{U_i\setminus T}(y)-1)^2\dd\mu(y)\dd\mu(x)=o(M).
\]
Since $R$ depends on $X_i$, we restrict the inner integral to
$R\subseteq T$ only after both replacements. When $i=m-1$, we have
$R\subseteq U_m$, so these triples contribute $o(M)$. For each of
the first three terms $Z$, Cauchy--Schwarz now gives
$\langle |Z-1|\rangle=o(M)$.

For the last term put $a_t=\mu(R\cap S_t)$ for $t>i$. Then
$a_{t+1}=d_{R\cap U_t}(X_t)$ for $i<t<m$. We need the first moment
here and the second in Claim~\ref{cl:pairs}. For $p=1$ and $p=2$,
\begin{equation}\label{eq:exchange}
 \I\sum_{i<t<m}a_{t+1}^p
 =\I\sum_{i<t<m}\int_{S_t}d_{R\cap U_t}(u)^p\dd\mu(u)+o(M).
\end{equation}
Indeed, $\sum_{i<t<m}a_{t+1}^p\le D^{p-1}\mu(R)$, so the left side
is $O(M)$. Summing over earlier pairs $(i,x)$ gives a function
determined before $X_t$ is chosen. Since $R(i,x)\subseteq N(x)$,
\[
 f_t(u):=\sum_{i<t}\int_{S_i}d_{R(i,x)\cap U_t}(u)^p\dd\mu(x)
 \le D^{p-1}\int_{N(u)}\sum_{i<t}\mu(S_i\cap N(y))\dd\mu(y)
 \le D^{p+1}.
\]
Lemma~\ref{lem:compare} applied to $f_t$ gives~\eqref{eq:exchange}.

For $p=1$, interchange the sums over $u$ and $y$ on the right of
\eqref{eq:exchange}. A vertex $y\in S_j$ lies in $U_t$ exactly when
$t<j$. Each exceptional triple contributes at most $D$, so
\[
 \Big\langle\sum_{i<t<j}d_{S_t}(y)\Big\rangle
 =\I\sum_{i<t<m}a_{t+1}+o(M)
 =\I\mu(R\setminus U_m)+o(M)=M+o(M).
\]
Averaging \eqref{eq:neighbours} over the remaining triples proves
the claim, since all four terms are bounded.
\end{proof}

\begin{claim}\label{cl:pairs}
We have $\langle\mu(R)\rangle=\I[\mu(R)^2]=o(M)$.
\end{claim}

\begin{proof}[Proof of Claim~\ref{cl:pairs}]
Put $b=\mu(R\cap(S_m\cup U_m))$. The total weight of exceptional
triples is $\I b=o(M)$. Since $b\le D$, we have $\I[b^2]\le D\I b=o(M)$.

We count ordered pairs in $R\times R$. Those with both vertices in
$S_m\cup U_m$ have total weight $b^2$. For each remaining pair, let
$S_j$ be the first layer containing at least one of its vertices.
Either both vertices lie in $S_j$, or one lies in $S_j$ and the other
in $U_j$. In the latter case, we count both orders. Thus
\[
 \I[\mu(R)^2]=\langle a_j\rangle
 +2\langle\mu(R\cap U_j)\rangle+\I[b^2].
\]

Since $R\subseteq T$, for every $A\subseteq R$ we have
$\mu(A)=d_A(y)+\mu(A\setminus N(y))\le d_A(y)+\mu(T\setminus N(y))$.
Taking $A=R\cap S_j$ and applying Claim~\ref{cl:neighbours}, we obtain
\[
 \I\sum_{i<t<m}a_t^2=\langle a_j\rangle
 \le\big\langle d_{S_j}(y)+\mu(T\setminus N(y))\big\rangle=o(M).
\]
Since $a_m\le b$, it follows that
$\I\sum_{i<t<m}a_{t+1}^2\le\langle a_j\rangle+\I[b^2]=o(M)$.

It remains to bound $\langle\mu(R\cap U_j)\rangle$.
By~\eqref{eq:exchange} with $p=2$,
\[
\begin{aligned}
 \big\langle d_{R\cap U_j}(y)^2\big\rangle
 &=\I\sum_{i<t<m}\int_{R\cap S_t}d_{R\cap U_t}(u)^2\dd\mu(u)\\
 &\le\I\sum_{i<t<m}\int_{S_t}d_{R\cap U_t}(u)^2\dd\mu(u)\\
 &=\I\sum_{i<t<m}a_{t+1}^2+o(M)=o(M).
\end{aligned}
\]
Now take $A=R\cap U_j$ in the bound for $\mu(A)$.
By Cauchy--Schwarz and Claim~\ref{cl:neighbours},
\[
\begin{aligned}
 \langle\mu(R\cap U_j)\rangle
 &\le\langle d_{R\cap U_j}(y)\rangle+\langle\mu(T\setminus N(y))\rangle\\
 &\le\sqrt{M\big\langle d_{R\cap U_j}(y)^2\big\rangle}
       +\langle\mu(T\setminus N(y))\rangle=o(M).
\end{aligned}
\]
Combining these estimates gives $\I[\mu(R)^2]=o(M)$, as required.
\end{proof}

\step{Step 3. Deriving a contradiction}
For $x\in S_i$, $y\in T$ and $z\in U_i$, put
$g(x,y,z)=d_{U_i\setminus(T\cup N(z))}(y)$.
If we choose $x$ and then $z\in T$, then $g(x,y,z)$ is the total
weight of the vertices missed by $z$ relative to $y$. In particular,
if $i\le m-2$ and $y\in S_{i+1}$, then
$g(X_i,y,X_{i+1})=\mu(R(i+1,y))$.

We give two estimates for
\[
 Q:=\E\sum_{i\le m-2}\int_{S_i}\int_T\int_T
 \one_{\{g(x,y,z)>1/2\}}\dd\mu(y)\dd\mu(z)\dd\mu(x).
\]

We first show that $Q\ge M-o(M)$. Take $y\in R$ and $z=X_{i+1}$.
For a nonexceptional triple $(i,x,y)$, we have $y\in S_j$ for some
$i+2\le j<m$. Since $N(z)\cap U_{i+1}=S_{i+2}$, the set $U_j$ is
disjoint from both $S$ and $N(z)$. As $T\setminus S=R$, we have
\[
 U_j\setminus R\subseteq U_i\setminus(T\cup N(z))
 \qquad\text{and hence}\qquad
 g(x,y,z)\ge d_{U_j}(y)-\mu(R).
\]
By the proof of Claim~\ref{cl:neighbours} and Claim~\ref{cl:pairs},
$\langle |d_{U_j}(y)-1|\rangle+\langle\mu(R)\rangle=o(M)$.
Since the exceptional triples have total weight $o(M)$, it follows
that $\langle\one_{\{g(x,y,X_{i+1})\le1/2\}}\rangle=o(M)$.

The sets $S,T$ and $R$ are determined before $X_{i+1}$ is chosen.
For each $i$, the total weight of the pairs $(x,y)$ is at most $D^2$.
We may therefore apply Lemma~\ref{lem:compare} to replace $X_{i+1}$
by a weighted sum over $S$. Since $T\setminus S=R$,
\[
 \Big\langle\int_T\one_{\{g\le1/2\}}\dd\mu(z)\Big\rangle
 \le\Big\langle\int_S\one_{\{g\le1/2\}}\dd\mu(z)\Big\rangle
      +\langle\mu(R)\rangle=o(M).
\]
By the proof of Claim~\ref{cl:neighbours}, $\langle\mu(T)\rangle=M+o(M)$.
The terms with $i=m-1$ contribute only $o(M)$, since $R\subseteq U_m$
in this case. Extending the range of $y$ from $R$ to $T$ now gives
$Q\ge M-o(M)$.

We next show that $Q=o(M)$. By Claim~\ref{cl:pairs},
\[
\begin{aligned}
 &\E\sum_{i\le m-2}\int_{S_{i+1}}
 \one_{\{g(X_i,y,X_{i+1})>1/2\}}\dd\mu(y)\\
 &\qquad=\E\sum_{i\le m-2}\int_{S_{i+1}}
 \one_{\{\mu(R(i+1,y))>1/2\}}\dd\mu(y)
 \le 4\I[\mu(R)^2]=o(M).
\end{aligned}
\]
Since the integral is at most $D$, applying Lemma~\ref{lem:compare}
to $X_{i+1}$ gives
\[
 \E\sum_{i\le m-2}\int_{S_{i+1}}\int_{S_{i+1}}
 \one_{\{g(X_i,y,z)>1/2\}}\dd\mu(y)\dd\mu(z)=o(M).
\]
Recall that $S_{i+1}=T(i,X_i)$. For each $x\in S_i$, the double
integral with $X_i=x$ is at most $D^2$ and is determined by
$X_1,\ldots,X_{i-1}$. Applying Lemma~\ref{lem:compare} to $X_i$
now gives~$Q=o(M)$, a~contradiction.
\end{proof}

\section{Proof of Proposition~\ref{prop:structure}}\label{sec:structure}

We use the notation of Section~\ref{sec:overview}. For distinct vertices
$u$ and $v$, write $F_{uv}=\partial^2 F/(\partial w_u\,\partial w_v)$.
Thus $rF_{uv}$ is the total weight of induced copies of $H$ containing
both $u$ and $v$, with $w_u$ and $w_v$ omitted. For a related use of
the polynomial $F$, see Kang, Liu and Lu~\cite{KLL}.

Let $\mathcal V=(V_1,\ldots,V_k)$ be a partition of $V$ into $k$
cyclically ordered parts. Write $\mathcal D(\mathcal V)$ for the set
of bad and missing edges and $\varepsilon(\mathcal V)$ for their
total weight. We omit $\mathcal V$ when the partition is clear.
By Section~\ref{sec:results-intro}, every induced copy of $H$ in $G^+$
either lies in a single part or is a transversal. Hence
\begin{equation}\label{eq:split}
 F^+=\frac1r e_h(b_1,\ldots,b_k)+\sum_{i=1}^k F_H(G[V_i],w).
\end{equation}

Suppose that Proposition~\ref{prop:structure} is false. Then there
exists a sequence of counterexamples in which $k$ tends to infinity
and $c$ tends to zero.
Since $\mu(V)=k$ and $F$ is homogeneous of degree $h$, we have
\begin{equation}\label{eq:local}
 \min_{v\in V}F_v\ge1-o(1)
 \qquad\text{and}\qquad
 F=\frac1h\sum_{v\in V}w_v F_v\ge1-o(1).
\end{equation}
All error bounds below are uniform in the vertices under consideration.

We first prove a counting lemma for arbitrary weighted graphs.
We order a cycle by choosing a starting vertex and a direction.
For a path, we choose one of the two directions. Let $A_t(v)$ denote
the total weight of ordered copies of $H$ with $v$ in position $t$,
omitting $w_v$. Then
\[
 2F_v=
 \begin{cases}
 A_1(v) &\text{for cycles},\\
 \displaystyle\frac1k\sum_{t=1}^h A_t(v) &\text{for paths},
 \end{cases}
 \qquad\text{and}\qquad
 \sum_{v\in V}w_v A_1(v)=2kF.
\]
For $J\subseteq V$, write $\partial_J=\prod_{u\in J}\partial_{w_u}$.

\begin{lemma}\label{lem:local-counts}
Let $d=\mu(N(v))$ and let $a$ be the degree in $H$ of the vertex
in position~$t$. Then
\begin{equation}\label{eq:ordered}
 A_t(v)\le d^a\exp\big(\mu(V)-d-h+1+a\big).
\end{equation}
If $\mu(V)=k+O(1)$ and $|J|=O(1)$, then $\partial_J A_t(v)=O(1)$
and $\partial_J F_v=O(1)$. In particular,
\begin{equation}\label{eq:pairbound}
 F_{uv}=O(1)\qquad\text{for all distinct }u,v.
\end{equation}
\end{lemma}

\begin{proof}
We first choose the $a$ neighbours of $v$ in the copy. The total
weight of these ordered choices is at most $d^a$. Fix such a choice
and put $U_0=V\setminus(N(v)\cup\{v\})$. The remaining $m=h-1-a$
vertices all lie in $U_0$.

For a cycle, we start at one of the two chosen neighbours and follow
the cycle away from $v$. For a path, we extend the path from each
chosen neighbour of $v$ towards the corresponding endpoint in turn.
At each step, let $S_i$ consist of all neighbours
of the current vertex in $U_{i-1}$ and put $U_i=U_{i-1}\setminus S_i$.
Since the copy is induced, no other vertex of $S_i$ can appear later.
By Lemma~\ref{lem:count}, the total weight of the choices for the
remaining vertices is at most
\[
 \exp\big(\mu(U_0)-m\big)\le\exp\big(\mu(V)-d-h+1+a\big).
\]
Multiplying by $d^a$ gives~\eqref{eq:ordered}.

Now suppose that $\mu(V)=k+O(1)$. Since $k-h\le1$ and
$d^ae^{-d}=O(1)$ for $a\in\{1,2\}$, \eqref{eq:ordered} gives
$A_t(v)=O(1)$. Increasing the weight of each vertex in $J$ by one
leaves the total weight at $k+O(1)$. Since $A_t(v)$ is multilinear
with nonnegative coefficients,
\mbox{$\partial_J A_t(v;w)\le A_t(v;w+\one_J)=O(1)$}.
The formula for $F_v$ above gives $\partial_J F_v=O(1)$.
Taking $J=\{u\}$ gives~\eqref{eq:pairbound}.
\end{proof}

For $v\in V$, let $d=\mu(N(v))$. By~\eqref{eq:ordered} and the formula
for $F_v$, we have
\[
 F_v\le\frac12\max_{1\le t\le h}A_t(v)=O\big((d+d^2)e^{-d}\big).
\]
The right-hand side tends to zero as $d$ grows. It follows
from~\eqref{eq:local} that $\mu(N(v))\le D$ for some absolute constant
$D\ge2$. Since $F_v>0$, every vertex $v$ has a neighbour $u$.
Thus $w_v\le\mu(N(u))\le D$.

For a cyclically ordered partition $\mathcal V$, define its error by
$\eta(\mathcal V)=\varepsilon(\mathcal V)+\sum_{i=1}^k(b_i-1)^2$.
We follow the three steps outlined in Section~\ref{sec:overview}.

In Section~\ref{sec:rough}, we apply Lemma~\ref{lem:layers} to obtain
a partition with $\eta=O(1)$. In Section~\ref{sec:refine}, we use
this partition to construct a new family of induced paths.
Applying Lemma~\ref{lem:layers} to this family gives a partition
with $\eta=o(1)$. In Section~\ref{sec:adjust}, we adjust the
partition and prove~that~$F^+-F\ge\varepsilon/2$.

\subsection{Finding a rough partition}\label{sec:rough}

By averaging, there exists a vertex $v_0$ with $A_1(v_0)\ge2F$.
Consider all ordered copies of $H$ starting at $v_0$. If $H=P_{k-1}$,
we delete $v_0$ from each copy. If $H=C_k$, we delete both $v_0$ and
the last vertex. The resulting induced paths have $m=k-2$ vertices
in $U_0=V\setminus\{v_0\}$ and meet $S_1=N(v_0)$ only at their first
vertex.

Let $W_1$ be the total weight of the distinct ordered paths obtained
in this way. For $H=P_{k-1}$, we have $W_1=A_1(v_0)$. For $H=C_k$,
fix one of the resulting paths. The possible choices for the deleted
last vertex lie in $N(v_0)$ and have total weight at most $D$.
Thus $A_1(v_0)\le DW_1$.
In~both~cases,
\[
 W_1\ge\frac{A_1(v_0)}{D}=\Omega(1)
 \qquad\text{and}\qquad 0\le L_1=2-w_{v_0}-\log W_1=O(1).
\]

Applying Lemma~\ref{lem:layers} with $B=\varnothing$, we obtain a path
for which $\Delta+\mu(U_m)+\sum_{i=1}^m(s_i-1)^2=O(1)$.
Put $\mathcal T=(\{v_0\},S_1,\ldots,S_m,U_m)$, where $U_m$ may be
empty. Since $S_1=N(v_0)$, every bad or missing edge not counted
by $\Delta$ has an endpoint in $U_m$. The two parts consecutive to
$U_m$ are $S_m$ and $\{v_0\}$. Hence
\[
 \varepsilon(\mathcal T)\le\Delta+\mu(U_m)(D+s_m+w_{v_0})=O(1).
\]
Since $w_{v_0}$ and $\mu(U_m)$ are both bounded, we conclude that
$\eta(\mathcal T)=O(1)$.

\subsection{Refining the partition}\label{sec:refine}

We will set aside one part of $\mathcal T$ and apply
Lemma~\ref{lem:layers} to the remaining vertices. The two neighbouring
parts will serve as $S_1$ and $B$.

Index the parts $T_i$ of $\mathcal T$ modulo $k$. Let $\mathcal D_i$
be the set of bad and missing edges with at least one endpoint in
$T_{i-3}\cup\cdots\cup T_{i+3}$. Put
\[
 \xi_i=\sum_{j=-3}^{3}(\mu(T_{i+j})-1)^2
 +\sum_{xy\in\mathcal D_i}w_xw_y.
\]
Each bad or missing edge belongs to at most $14$ of the sets
$\mathcal D_i$. Hence $\sum_i\xi_i\le14\eta(\mathcal T)=O(1)$,
so $\xi_i\le k^{-1/2}$ for all but $O(\sqrt k)$ indices.

Let $\mathcal F_i$ be the family of ordered copies of $H$ starting
in $T_i$. Its total weight is\linebreak
$P_i=\sum_{v\in T_i}w_v A_1(v)$.
Since $\mu(T_i)=O(1)$ uniformly in $i$, Lemma~\ref{lem:local-counts}
gives~$P_i=O(1)$.~Thus
\[
 \frac1k\sum_{\xi_i\le k^{-1/2}}P_i
 =\frac1k\sum_iP_i-o(1)
 =2F-o(1)\ge2-o(1).
\]
After relabelling, we may assume that $\xi_0\le k^{-1/2}$ and
$P_0\ge2-o(1)$.

For each $xy\in\mathcal D_0$, we discard all copies in $\mathcal F_0$
containing both $x$ and $y$. By Lemma~\ref{lem:local-counts}, the copies
starting at $x$ or $y$ contribute $O(w_xw_y)$. Those starting elsewhere
in $T_0$ contribute $O(\mu(T_0)w_xw_y)=O(w_xw_y)$. We also discard copies
contained in $T_0$. Since each copy has at most $2k$ orderings,
the total weight of the discarded copies is at most
$O(\xi_0)+2k\mu(T_0)^h/h!=o(1)$.

Let $J=(x_1,\ldots,x_h)$ be a remaining copy. For each $-3\le j\le3$,
the vertices of $J$ in $T_j$ have the same neighbours in
$V(J)\setminus T_j$. Since $J$ meets at least two parts, the argument
in Section~\ref{sec:results-intro} gives $|V(J)\cap T_j|\le1$.

The remaining copies have total weight at least $2-o(1)$. In each
such copy, $x_2$ lies in $T_{-1}$ or $T_1$. Reversing the cyclic
order if necessary, we may assume that the copies with $x_2\in T_{-1}$
have total weight at least $1-o(1)$. We keep only these copies.

We now set aside $T_1$. Since $x_1\in T_0$ and
$V(J)\cap T_{-1}=\{x_2\}$, we have
\[
 V(J)\cap T_1=N_J(x_1)\setminus\{x_2\}
 =\begin{cases}
 \varnothing &\text{if } H=P_{k-1},\\
 \{x_k\} &\text{if } H=C_k.
 \end{cases}
\]
We leave each path unchanged and delete the last vertex of each cycle.

Let $W_2$ be the total weight of the distinct ordered paths on $m=k-1$
vertices obtained in $U_0=V\setminus T_1$. For each path obtained
from a cycle, the possible choices for the deleted vertex have total
weight at most $\mu(T_1)$. Since $\mu(T_1)=1+o(1)$, we have
\[
 W_2\ge\frac{1-o(1)}{\max\{1,\mu(T_1)\}}=1-o(1)
 \qquad\text{and}\qquad
 0\le L_2=1-\mu(T_1)-\log W_2=o(1).
\]

Take $S_1=T_0$ and $B=T_2$. Each path meets $T_0$ only at its first
vertex and can meet $T_2$ only at its last vertex. Indeed, an internal
vertex in $T_2$ would have both neighbours in $T_3$, since $T_1$ is
absent. This is impossible because each path contains at most one
vertex in $T_3$. Since $\mu(T_2)=1+o(1)$, Lemma~\ref{lem:layers}
gives a path for which
\[
 \Delta+\mu(S_m\dif T_2)+\mu(U_m)+\sum_{i=1}^m(s_i-1)^2=o(1).
\]

Insert $T_1$ between $S_m$ and $S_1=T_0$. The two parts adjacent
to $T_1$ in the cyclic order are now $T_0$ and $S_m$, instead of
$T_0$ and $T_2$. Add $U_m$ to $S_1$. The bad and missing edges
incident with $U_m$ have total weight at most
$\mu(U_m)(D+s_2+\mu(T_1))=o(1)$. Thus the resulting
partition~$\mathcal V$~satisfies
\[
 \varepsilon(\mathcal V)\le\Delta+\xi_0+\mu(T_1)\mu(S_m\dif T_2)
 +O(\mu(U_m))=o(1).
\]
Since $\mu(T_1)=1+o(1)$ and $\mu(U_m)=o(1)$, we have
$\eta(\mathcal V)=o(1)$.

\subsection{Adjusting the partition}\label{sec:adjust}

For the partition $\mathcal V$ obtained in Section~\ref{sec:refine},
we have $\sum_{v\in V}w_v\delta_v=2\varepsilon=o(1)$. However,
$\delta_v$ may still be large for vertices of small weight. We will
move some vertices so that $\max_{v\in V}\delta_v=o(1)$ while
keeping $\eta=o(1)$.

In a cyclic partition, every vertex $v\in V_i$ satisfies
$N(v)\setminus V_i=V_{i-1}\cup V_{i+1}$. We use this observation
to determine where to place each vertex.

Fix $v\in V$. Independently choose a representative $Y_j$ from each
part $V_j$, with\linebreak
$\Prob(Y_j=x)=w_x/b_j$ for $x\in V_j$.
Let $I=\{j:vY_j\in E(G)\}$. We say that $I$ \emph{fits} position~$i$
if~\mbox{$\{i-1,i+1\}\subseteq I\subseteq\{i-1,i,i+1\}$}.

View the positions as the vertices of $C_k$. For $k\ge5$, any two
distinct vertices have different neighbourhoods outside the pair.
Since these neighbourhoods have the same size, they differ in at
least two vertices. If $I$ and $I'$ fit distinct positions, then
$|I\dif I'|\ge2$. In particular, $I$ fits at most one position.

Let $E$ be the event that $I$ fits some position. We use the bound
on $F_v$ to choose a part for $v$ and the bound on $F_{vu}$ to
estimate the loss in $F$.

\begin{lemma}\label{lem:fit}
Suppose that $\eta=o(1)$. For every vertex $v$, we have
\begin{equation}\label{eq:fit}
 F_v\le\Prob(E)+o(1)
 \qquad\text{and}\qquad F_{vu}\le\Prob(E\mid Y_j=u)+o(1).
\end{equation}
The second bound holds for every $u\in V_j\setminus\{v\}$ with
$\delta_u=o(1)$.
\end{lemma}

\begin{proof}
We first show that copies with two vertices other than $v$ in the
same part contribute $o(1)$ to each count.

We discard all copies containing a pair $xy\in\mathcal D$ with
$v\notin\{x,y\}$. By Lemma~\ref{lem:local-counts}, these copies
contribute $O(\varepsilon)$ to $F_v$ and $O(\varepsilon+\delta_u)$
to $F_{vu}$. The term $O(\delta_u)$ comes from pairs in $\mathcal D$
incident with $u$.

Let $t=\lceil\sqrt{k}\rceil$. If $H=P_{k-1}$, we also discard copies
in which $v$ lies within distance $t$ of an endpoint. By
Lemma~\ref{lem:local-counts}, both $A_s(v)$ and $\partial_{\{u\}}A_s(v)$
are $O(1)$. Thus the $O(t)$ possible positions of $v$ contribute
$O(t/k)=o(1)$ to each count.

For either count, let $B_i$ denote the contribution of copies with
at least $t$ vertices in $V_i$. Doubling the weights of all vertices
in $V_i$ increases the total weight by $b_i=1+o(1)$. Since each
count omits at most two vertex weights, Lemma~\ref{lem:local-counts}
gives
\[
 2^{t-2}B_i=O(1)
 \qquad\text{and hence}\qquad
 \sum_{i=1}^k B_i=O(k2^{2-t})=o(1).
\]
We discard these copies as well.

Deleting $v$ from a remaining copy leaves one or two paths, each on
at least $t$ vertices. Each path meets at least two parts, and no pair
of the remaining vertices belongs to $\mathcal D$. By the argument in
Section~\ref{sec:results-intro}, the vertices of each path lie in
distinct parts. If two vertices $x$ and $y$ on different paths
belonged to the same part, every neighbour of $x$ on its path would
also be adjacent to $y$, a contradiction.

For each $J\subseteq[k]$ with $|J|=k-h+1$, let $E_J$ be the event
that $\{v\}\cup\{Y_\ell:\ell\notin J\}$ induces one of the remaining
copies. Each such copy determines $J$ uniquely. Put $N=\sum_J\one_{E_J}$.

Since $\eta=o(1)$, we have $b_i=1+o(1)$ uniformly in $i$.
Using $\sum_i(b_i-1)=0$, we obtain
\mbox{$\sum_i\log b_i=O(\sum_i(b_i-1)^2)=o(1)$}.
Hence $\prod_{i\notin J}b_i=1+o(1)$ whenever $|J|=O(1)$.

By the sampling probabilities,
\begin{equation}\label{eq:representatives}
 F_v=\frac1r\sum_J\Prob(E_J)\prod_{\ell\notin J} b_\ell+o(1)
     =\frac{1+o(1)}r\,\E N+o(1).
\end{equation}
For $F_{vu}$, we fix $Y_j=u$ and sum over sets $J$ with $j\notin J$.
Thus
\[
 F_{vu}=\frac1r\sum_{J:\,j\notin J}\Prob(E_J\mid Y_j=u)
    \prod_{\ell\notin J\cup\{j\}} b_\ell+o(1)
 \le\frac{1+o(1)}r\,\E(N\mid Y_j=u)+o(1).
\]

It remains to show that $N/r\le\one_E+O(1/k)$ for every choice of
representatives.

Suppose first that $H=C_k$. If $E_{\{i\}}$ occurs, then
$\{Y_\ell:\ell\ne i\}$ induces a path with endpoints $Y_{i-1}$ and $Y_{i+1}$.
Hence $I\setminus\{i\}=\{i-1,i+1\}$, so $I$ fits position~$i$.
Since $I$ fits at most one~position,~$N\le\one_E$.

Now suppose that $H=P_{k-1}$ and $N>0$. Whenever $E_J$ occurs,
we have $|J|=|I\setminus J|=2$, since $v$ is an internal vertex of
the path. Thus $|I|\le4$. Let $I^+$ consist of $I$ and its neighbours
in the cyclic order. Then $|I^+|\le12$.

Suppose that $E_J$ occurs and $J\nsubseteq I^+$. Write $J=\{i,\ell\}$
with $\ell\notin I^+$. The two neighbours of $v$ are endpoints of
the paths obtained by deleting $v$. Hence
$I\setminus J\subseteq\{i-1,i+1,\ell-1,\ell+1\}$.
It follows that $I\setminus\{i\}=I\setminus J=\{i-1,i+1\}$, so $I$
fits position~$i$. Since there is at most one such $i$,
$N\le\binom{|I^+|}{2}+(k-1)\one_E=(k-1)\one_E+O(1)$.
As $r=k$, this gives the desired bound. Thus
\begin{align*}
 F_v
 &=\frac1r\,\E N+o(1)
 \le\Prob(E)+o(1),\\
 F_{vu}
 &\le\frac1r\,\E(N\mid Y_j=u)+o(1)
 \le\Prob(E\mid Y_j=u)+o(1).\qedhere
\end{align*}
\end{proof}

We now choose a part for each vertex. Fix $v\in V$ and put
\[
 p_j=\Prob(j\in I)=\frac{\mu(N(v)\cap V_j)}{b_j}
 \qquad\text{and}\qquad
 q_j=\min\{p_j,1-p_j\}.
\]
By independence, $\Prob(I=S)$ is maximized at $S=I_*:=\{j:p_j\ge1/2\}$.
Since $b_j\ge1/2$, we have $\sum_j q_j\le\sum_j p_j\le2D$.
Using $1-q\ge e^{-2q}$ for $0\le q\le1/2$, we obtain
\[
 P:=\Prob(I=I_*)=\prod_j(1-q_j)\ge e^{-2\sum_j q_j}\ge e^{-4D}.
\]

By~\eqref{eq:local} and~\eqref{eq:fit}, $\Prob(E^c)=o(1)$.
Thus $I_*$ fits a unique position $i=i(v)$. For every $j\ne i$,
the set $I_*\dif\{j\}$ no longer fits position~$i$. It cannot fit
any other position, since two sets that fit distinct positions
differ in at least two elements. Hence
\[
 P\sum_{j\ne i}\frac{q_j}{1-q_j}
 =\sum_{j\ne i}\Prob(I=I_*\dif\{j\})
 \le\Prob(E^c)=o(1).
\]
Since $P\ge e^{-4D}$, it follows that $\sum_{j\ne i}q_j=o(1)$.

Let $\widetilde\delta_v$ denote the value of $\delta_v$ after moving
$v$ alone to $V_i$. Since $I_*$ fits position~$i$,
\[
 \widetilde\delta_v
 \le\sum_{j\in\{i-1,i+1\}}b_j(1-p_j)
 +\sum_{j\notin\{i-1,i,i+1\}}b_jp_j
 =\sum_{j\ne i}b_jq_j=o(1).
\]

We now move all vertices to their chosen parts simultaneously.
Let $V_{\mathrm{move}}=\{v\in V:v\notin V_{i(v)}\}$ and put
$\rho=\mu(V_{\mathrm{move}})$.

Fix $v\in V_{\mathrm{move}}$ and suppose that $v\in V_a$. In $C_k$, at least two
vertices outside $\{a,i(v)\}$ are adjacent to exactly one of $a$
and $i(v)$. Let $s$ and $t$ be two such vertices. Each vertex in
$V_s\cup V_t$ contributes its weight to exactly one of $\delta_v$
and $\widetilde\delta_v$. Hence
$\delta_v+\widetilde\delta_v\ge b_s+b_t=2+o(1)$.
Since $\widetilde\delta_v=o(1)$ uniformly in $v$, we have
$\delta_v\ge2-o(1)$ for every $v\in V_{\mathrm{move}}$. Thus
\[
 (2-o(1))\rho\le\sum_{v\in V_{\mathrm{move}}}w_v\delta_v
 \le\sum_{v\in V}w_v\delta_v=2\varepsilon=o(1).
\]

Let $\mathcal V'$ be the resulting partition and use primes for the
corresponding quantities. For each \mbox{$v\in V$}, moving the other vertices
changes $\widetilde\delta_v$ by at most $\rho$. Hence
$\delta'_v\le\widetilde\delta_v+\rho=o(1)$ uniformly~in~$v$.

Since $\sum_i|b'_i-b_i|\le2\rho=o(1)$, we have
$\sum_i(b'_i-1)^2=o(1)$. Every pair in
$\mathcal D'\setminus\mathcal D$ meets~$V_{\mathrm{move}}$,~so
\[
 \varepsilon'\le\varepsilon+\sum_{v\in V_{\mathrm{move}}}w_v\delta'_v
 \le\varepsilon+\rho\max_{v\in V}\delta'_v=o(1).
\]
Thus $\eta(\mathcal V')=o(1)$.

We now write $V_i$ for the new parts and choose the representatives
as before. It remains to show that $F^+-F\ge\varepsilon/2$.

We first bound the loss in $F$ when we delete all bad edges and add
all missing edges. Fix $vu\in\mathcal D$ with $v\in V_i$ and $u\in V_j$.
If $Y_j=u$, then $I$ cannot fit position~$i$. If $I$ fits another
position, it differs in at least two elements from every set that
fits position~$i$. Hence $vY_\ell\in\mathcal D$ for some
$\ell\notin\{i,j\}$.
By Lemma~\ref{lem:fit} and the union bound,
\[
 F_{vu}\le\Prob(E\mid Y_j=u)+o(1)
 \le\sum_{\ell\notin\{i,j\}}\Prob(vY_\ell\in\mathcal D)+o(1)
 \le2\delta_v+o(1)=o(1),
\]
where the last inequality follows from $b_\ell\ge1/2$.

If $G[A]\cong H$ and $G^+[A]\not\cong H$, then $A$ contains both
endpoints of some pair in $\mathcal D$. Thus the loss in $F$ is at most
$\sum_{vu\in\mathcal D}w_vw_uF_{vu}=o(1)\varepsilon$.

We next bound the gain in $F$. Fix $vu\in\mathcal D$ as above.
Let $S$ be an $h$-subset of $[k]$ containing $i$ and $j$. Set $Y_i=v$
and $Y_j=u$. For each $\ell\in S\setminus\{i,j\}$, choose $Y_\ell$
independently as before. Let $A=\{Y_\ell:\ell\in S\}$.
By the union bound, the probability that $A$ contains another pair
in $\mathcal D$ is at most
$2(\delta_v+\delta_u)+4\varepsilon=o(1)$.

We have $G^+[A]\cong H$. If $vu$ is the only pair in $\mathcal D$
contained in $A$, then $|e(G[A])-e(H)|=1$. Hence $G[A]\not\cong H$.
Thus, as in~\eqref{eq:representatives}, the gain for each choice
of $S$ is at least
\[
 \frac{(1-o(1))w_vw_u}{r}
 \prod_{\ell\in S\setminus\{i,j\}} b_\ell
 =\frac{(1-o(1))w_vw_u}{r}.
\]

Each such copy determines both $S$ and $vu$ uniquely. Summing over
all choices of $S$ and $vu$, we obtain
\[
 \begin{aligned}
 F^+-F
 &\ge (1-o(1))\frac{\binom{k-2}{h-2}}{\binom{k}{h}}
 \sum_{vu\in\mathcal D}w_vw_u-o(1)\varepsilon=(1-o(1))\varepsilon\ge\frac{\varepsilon}{2}.
 \end{aligned}
\]
Since $b_i=1+o(1)$ uniformly in $i$ and $\prod_i b_i=1+o(1)$,
the partition satisfies all three bounds in
Proposition~\ref{prop:structure} for sufficiently large $k$.
This contradicts our choice of counterexamples.\hfill$\square$

\section{Proofs of the main results}\label{sec:results}

In this section, we use Proposition~\ref{prop:structure} to prove
Theorems~\ref{density}--\ref{stability}.

\subsection{Proof of Theorem~\ref{density}}\label{sec:density-proof}

We first prove a weighted version of the upper bounds in
Theorem~\ref{density}.

\begin{proposition}\label{prop:weighted}
Let $\alpha=1/(k^h-k)$. For all sufficiently large $k$, every graph
$G$ on $V$ with nonnegative vertex weights satisfies
\begin{equation}\label{eq:weighted}
 Q(G,w):=F_H(G,w)+\alpha\sum_{v\in V}w_v^h\le\alpha\mu(V)^h.
\end{equation}
For the equality case, we may ignore vertices of weight zero. If at most
one vertex remains, then equality holds. Otherwise, equality holds if and only if the
remaining graph admits a cyclic partition into $k$ parts of equal
mass, each attaining equality in~\eqref{eq:weighted} with its
original weights.
\end{proposition}

\begin{proof}
We proceed by induction on the number of positive weights. If at
most one weight is positive, then $F=0$ and equality holds.
Otherwise, we delete all vertices of weight zero. By homogeneity,
we may assume that $\mu(V)=k$.

On the remaining vertex set $V$, we maximize $Q$ over all graphs
and all nonnegative vertex weights of total mass $k$. A maximum
exists by compactness. Let $(G,w)$ be a maximizer. If some $w_v=0$,
then~\eqref{eq:weighted} follows by induction. We may thus assume
that all weights are positive.

To apply Proposition~\ref{prop:structure}, we show that
$F_v\ge1-o(1)$ for every $v\in V$. Write \mbox{$Q_v=\partial Q/\partial w_v$}.
Fix distinct $u,v\in V$. For $t$ sufficiently close to zero, replace
$w_u$ and $w_v$ by $w_u+t$ and $w_v-t$, respectively. Since $Q$ is
maximal at $t=0$, we have $Q_u=Q_v$. By homogeneity,
\mbox{$kQ_v=\sum_{u\in V}w_uQ_u=hQ$}.

We first bound the weight of each vertex. Putting all the weight
on one vertex gives $Q\ge\lambda$, where $\lambda=\alpha k^h$.
Fix $v\in V$ and put $s=w_v/k$. We have \mbox{$F_v=Q_v-h\alpha w_v^{h-1}$}.
Since $w_vF_v$ is the contribution to $F$ from copies containing $v$,
we obtain
\[
 hs(Q-\lambda s^{h-1})=w_vF_v\le F\le Q-\lambda s^h.
\]
Using $Q\ge\lambda$, we obtain $(h-1)(s-s^h)\le1-s$.
Since $0<s<1$, it follows that \mbox{$(h-1)(s+\cdots+s^{h-1})\le1$}.
In particular, $s\le1/(h-1)$. Thus, uniformly in $v$,
\[
 F_v=\frac hk(Q-\lambda s^{h-1})
 \ge\frac{h\lambda}{k}\left(1-\frac{1}{(h-1)^{h-1}}\right)
 =1-o(1).
\]

For sufficiently large $k$, Proposition~\ref{prop:structure} gives
a partition with $F^+-F\ge\varepsilon/2$. Since the vertex weights
remain unchanged, the maximality of $Q$ gives $F^+\le F$.
Thus $\varepsilon=0$ and the partition~is~cyclic.

Let $V_1,\ldots,V_k$ be the parts and put $b_i=\mu(V_i)$.
By~\eqref{eq:split} and the induction hypothesis,
\[
 \begin{aligned}
 Q&=\sum_{i=1}^k Q(G[V_i],w)+\frac{e_h(b_1,\ldots,b_k)}r\le\alpha\sum_{i=1}^k b_i^h+\frac{e_h(b_1,\ldots,b_k)}r.
 \end{aligned}
\]

We now bound the contribution of the transversals. The bound holds
for all $b_1,\ldots,b_k>0$. Choose
$(Z_1,\ldots,Z_h)$ uniformly at random from the $k^h-k$ nonconstant
$h$-tuples in $[k]^h$. Then choose $J$ uniformly among the
$h$-subsets of $[k]$ containing all the entries of the tuple.

By symmetry, $J$ is uniformly distributed over all $h$-subsets of
$[k]$. Given $J$, each $Z_\ell$ is uniformly distributed on $J$.
Hence, by AM--GM,
\[
 \begin{aligned}
 \E\left[\prod_{\ell=1}^h b_{Z_\ell}\,\middle|\,J\right]
 &\ge\exp\left(\sum_{\ell=1}^h\E[\log b_{Z_\ell}\mid J]\right)=\exp\left(\sum_{j\in J}\log b_j\right)
 =\prod_{j\in J}b_j.
 \end{aligned}
\]
Taking expectations, we obtain
\begin{equation}\label{eq:mixed}
 \frac{(\sum_i b_i)^h-\sum_i b_i^h}{k^h-k}
 =\E\prod_{\ell=1}^h b_{Z_\ell}
 \ge\E\prod_{j\in J}b_j
 =\frac{e_h(b_1,\ldots,b_k)}r.
\end{equation}
Substituting~\eqref{eq:mixed} into the bound for $Q$
proves~\eqref{eq:weighted}.

Equality in~\eqref{eq:mixed} requires equality in AM--GM for every
$J$. For distinct $i,j\in J$, both $(i,\ldots,i,j)$ and
$(j,\ldots,j,i)$ have positive conditional probability. Hence
$b_i^{h-1}b_j=b_j^{h-1}b_i$, which gives $b_i=b_j$. Since every pair
of indices lies in some $J$, equality in~\eqref{eq:mixed} holds if
and only if $b_1=\cdots=b_k$.

Now suppose that equality holds in~\eqref{eq:weighted} and at least
two weights are positive. After deleting the vertices of weight
zero and normalizing the total mass to $k$, we obtain a maximizer
of $Q$. The argument above gives a cyclic partition into $k$ parts
of equal mass, with equality in~\eqref{eq:weighted} in each part.
The converse follows from~\eqref{eq:split} and~\eqref{eq:mixed}.
\end{proof}

\begin{proof}[Proof of Theorem~\ref{density}]
Taking $w_v=1$ for every $v\in V$ in Proposition~\ref{prop:weighted}
gives \mbox{$I(H,n)\le\frac{r(n^h-n)}{k^h-k}$}.

Equality holds for $n=1$. For $n>1$, Proposition~\ref{prop:weighted}
shows that a graph attains the bound if and only if it admits a
cyclic partition into $k$ parts of equal size, each attaining the
bound. By induction on $n$, equality holds if and only if $n=k^j$
for some integer $j\ge0$. For $j\ge1$, the induction hypothesis
determines each part up to isomorphism. The cyclic order determines
all edges between the parts. Thus the balanced iterated blow-up of
$C_k$ is the unique extremal graph up to isomorphism.

Finally, averaging over vertex deletions shows that
$I(H,n)/\binom nh$ is nonincreasing for $n\ge h$. Taking $n=k^j$
and letting $j$ tend to infinity, we obtain $i(H)=rh!/(k^h-k)$,
as required.
\end{proof}

\subsection{Proof of Theorem~\ref{finite}}

Let $c$ be as in Proposition~\ref{prop:structure} and choose $C_0\ge1$
with $C_0^{-2}<c/2$. For sufficiently large $k$ and $n\ge C_0k^{3/2}$,
let $G$ be an $n$-vertex extremal graph for $H$. Give each vertex
weight $\omega=k/n$.

To bound $F$ from below, consider an $n$-vertex graph with a balanced
cyclic partition and the same vertex weights. Write $b_i=1+t_i$ for
the mass of the $i$th part. Then $\sum_i t_i=0$ and
$|t_i|\le\omega\le1/2$. By extremality, $F$ is at least the contribution
of the transversals in this graph. By AM--GM and
$\log(1+t_i)\ge t_i-t_i^2$,
\[
 F\ge\frac{e_h(b_1,\ldots,b_k)}r
 \ge\left(\prod_{i=1}^k b_i\right)^{h/k}
 \ge e^{-h\omega^2}\ge1-k\omega^2\ge1-C_0^{-2}.
\]

Choose $u\in V(G)$ with $F_u=\max_x F_x$. Since $\sum_x w_xF_x=hF$,
we have $F_u\ge hF/k$.

For $v\ne u$, let $G'$ be obtained from $G$ by replacing $v$ with
a nonadjacent twin of $u$. No induced copy of $H$ in $G'$ contains
both $u$ and $v$, since they have the same neighbours outside the
pair. Thus the copies containing $v$ in $G'$ correspond exactly to
the copies containing $u$ but not $v$ in $G$. By extremality,
\[
 F_H(G',w)-F_H(G,w)=\omega(F_u-\omega F_{uv}-F_v)\le0.
\]
Since $F_{uv}=O(1)$ by~\eqref{eq:pairbound}, we obtain
\mbox{$\min_v F_v\ge\frac hk(1-C_0^{-2})-O(\omega)>1-c$}
for sufficiently large~$k$. Proposition~\ref{prop:structure} and
extremality give $\varepsilon/2\le F^+-F\le0$. Thus the partition
given by \mbox{Proposition~\ref{prop:structure}} is cyclic. By~\eqref{eq:split},
each part induces an extremal graph for~$H$.

It remains to show that the partition is balanced. We now count
induced copies of $H$ without weights. Suppose that two parts $A$
and $B$ have sizes $a$ and $b$, respectively, with $a\ge b+2$.
Put~\mbox{$f(t)=I(H,t)$}.

By averaging, some vertex $x\in A$ lies in at most $hf(a)/a$
induced copies of $H$ in $G[A]$. Similarly, some vertex $y\in B$
lies in at least $hf(b)/b$ induced copies of $H$ in $G[B]$.
We delete $x$ and add a nonadjacent twin of $y$ to $B$.
The partition remains cyclic.

Put $d_t=f(t)/\binom th$ for $t\ge h$ and $d_t=1$ otherwise.
By Section~\ref{sec:density-proof}, $d_t$ is nonincreasing for $t\ge h$.
Since $d_h=1$, we have $d_a\le d_b\le1$. Hence, using
\mbox{$hf(t)/t=d_t\binom{t-1}{h-1}$}, the net loss within the parts is at most
\[
 h\left(\frac{f(a)}a-\frac{f(b)}b\right)
 \le\binom{a-1}{h-1}-\binom{b-1}{h-1}
 \le(a-b)\binom{a-2}{h-2}.
\]

Let $\mathbf m=(m_1,\ldots,m_{k-2})$ be the sizes of the remaining
parts. By Proposition~\ref{prop:structure}, \mbox{$m_i\ge(0.9/1.1)a>0.8a$}
for every $i$. Since $a+b$ is unchanged, the gain in transversals is
\[
 \begin{aligned}
 e_h(a-1,b+1,\mathbf m)-e_h(a,b,\mathbf m)
 &=(a-b-1)e_{h-2}(\mathbf m)\ge(a-b-1)(0.8a)^{h-2}.
 \end{aligned}
\]
Since $a-b\le2(a-b-1)$, we have
\[
 \frac{(a-b)\binom{a-2}{h-2}}{(a-b-1)(0.8a)^{h-2}}
 \le\frac{2}{(h-2)!\,0.8^{h-2}}=o(1).
\]
Thus the gain exceeds the loss for sufficiently large $k$,
contradicting the extremality of $G$.

Hence the partition is balanced. Counting transversals and copies
within the parts gives the formula in Theorem~\ref{finite}.
Conversely, every balanced cyclic partition into extremal parts
gives the same count, regardless of the cyclic order of the
parts.\hfill$\square$

\subsection{Proof of Theorem~\ref{stability}}

Fix a sufficiently large $k$ and give each vertex of $G_n$ weight
$k/n$. By Theorem~\ref{density} and our assumption, $F=\lambda+o(1)$,
where $\lambda=\alpha k^h=k^h/(k^h-k)$.

Let $c$ be as in Proposition~\ref{prop:structure}. For sufficiently
large $k$, we have $\lambda\le2$ and $h\lambda/k\ge1-c/2$. We
repeatedly delete a vertex $v$ with $F_v<1-c$, keeping the other
weights fixed. Each deletion decreases $F$ by
\mbox{$(k/n)F_v<(k/n)(1-c)$}.

We first show that we delete only $o(n)$ vertices. At any step,
let $t$ be the total weight of the deleted vertices and let $F'$
be the value of $F$ on the remaining graph. By the bound on the
loss at each step and~\eqref{eq:weighted}, we have
\[
 \lambda-o(1)-(1-c)t
 \le F'\le\lambda(1-t/k)^h
 \le\lambda-(1-c/2)t+t^2.
\]
The last inequality follows from
$(1-t/k)^h\le e^{-ht/k}\le1-ht/k+(ht/k)^2/2$.

Thus $t(c/2-t)\le o(1)$ after each deletion. Suppose that $t\ge c/4$
for the first time. Then \mbox{$c/4\le t<c/4+k/n$}, so
\mbox{$t(c/2-t)=c^2/16+o(1)$}, a contradiction. Hence $t<c/4$, which
gives $t=o(1)$. Therefore, we delete only $o(n)$ vertices.

Let $n'=n-o(n)$ be the number of remaining vertices. We now give
each of them weight $k/n'$. This multiplies $F'$ by
$(n/n')^h=1+o(1)$ and each $F_v$ by $(n/n')^{h-1}\ge1$.
Thus $F=\lambda+o(1)$ and $F_v\ge1-c$ for every remaining vertex~$v$.

Apply Proposition~\ref{prop:structure} to the remaining graph.
Let $V_1,\ldots,V_k$ be the resulting parts and put
$F^{(i)}=F_H(G_n[V_i],w)$. Since $F^+-F\ge\varepsilon/2$, it follows
from~\eqref{eq:split}, \eqref{eq:weighted} and~\eqref{eq:mixed} that
\[
 \lambda-o(1)+\frac{\varepsilon}{2}
 \le F^+=\frac{e_h(b_1,\ldots,b_k)}r+\sum_i F^{(i)}
 \le\frac{e_h(b_1,\ldots,b_k)}r+\alpha\sum_i b_i^h
 \le\lambda.
\]
Hence $\varepsilon=o(1)$. By Proposition~\ref{prop:structure},
$0.9\le b_i\le1.1$ for every $i$. The preceding inequalities show
that every limit point of $(b_1,\ldots,b_k)$ gives equality
in~\eqref{eq:mixed}. Since $\sum_i b_i=k$, the only possible limit
point is $(1,\ldots,1)$. Thus $b_i=1+o(1)$ for every~$i$.

The same inequalities give
\mbox{$0\le\alpha b_i^h-F^{(i)}\le\sum_{j=1}^k(\alpha b_j^h-F^{(j)})=o(1)$}.
With weight $k/|V_i|$ on each vertex of $G_n[V_i]$, we obtain
\mbox{$\bigl(\frac{k}{b_i}\bigr)^h F^{(i)}=\lambda+o(1)$}. Thus each part is
\mbox{asymptotically extremal}.

In the remaining graph, each vertex has weight $k/n'$. Hence
\[
 |V_i|=\frac{n'}k b_i=\frac nk+o(n)
 \qquad\text{and}\qquad
 |\mathcal D|=\varepsilon\left(\frac{n'}k\right)^2=o(n^2).
\]
We delete all bad edges and add all missing edges. We then restore
the deleted vertices and move $o(n)$ vertices between parts to
balance the partition. To keep the partition cyclic, we need only
change edges incident with these $o(n)$ vertices. This requires
$o(n^2)$ further edge changes. Since at most
\mbox{$o(n)\binom{n-1}{h-1}=o(n^h)$} sets of $h$ vertices contain
a restored or moved vertex, each part remains asymptotically extremal.

We can therefore repeat the argument inside each part to any fixed
depth $\ell$, changing $o(n^2)$ edges in total. Each of the $k^\ell$
parts at depth $\ell$ has $n/k^\ell+O(1)$ vertices. Completing the
balanced iterated blow-up of $C_k$ inside these parts requires at
most $n^2/(2k^\ell)+O(n)$ further edge changes. Since $\ell$ is
arbitrary, the minimum number of edge changes is $o(n^2)$.\hfill$\square$

\section*{Declaration on the use of AI}

The authors used GPT~6.3 Astra~Ultra to generate and check the proof
and to help draft and polish the manuscript. The original proof of
the Pippenger--Golumbic conjecture for long cycles gave an explicit
threshold $k_0<10^6$. However, keeping track of the constants made
the proof much longer. The authors then used GPT~6.3 Astra~Pro to
simplify the proof without specifying $k_0$. The authors have
independently verified all proofs in this paper.


\begin{thebibliography}{99}
\setlength{\itemsep}{1pt plus 1pt minus 0.5pt}
\setlength{\parskip}{2pt plus 1pt minus 0.5pt}
\bibitem{BHLP} J. Balogh, P. Hu, B. Lidick\'y and F. Pfender,
\doi{10.1016/j.ejc.2015.08.006}{Maximum density of induced 5-cycle is achieved by an iterated blow-up of 5-cycle},
\emph{European J. Combin.} \textbf{52} (2016), 47--58.

\bibitem{Six} L. Bodn\'ar, J. Gao, J. Le\'on, X. Liu, O. Pikhurko and S. Sun,
The inducibility of 6-vertex graphs, \arx{2606.00290} (2026).

\bibitem{BodP} L. Bodn\'ar and O. Pikhurko,
\doi{10.37236/14612}{Some exact inducibility-type results for graphs via flag algebras},
\emph{Electron. J. Combin.} \textbf{33} (2026), P2.39.

\bibitem{Brandt} A. T. Brandt,
\href{https://digital.auraria.edu/works/publication-dissertation/1y5bb-fcs41}{\emph{Computational approaches in graph theory}},
Ph.D. thesis, University of Colorado Denver, 2016.

\bibitem{BS} J. I. Brown and A. Sidorenko,
\doi{10.1002/jgt.3190180610}{The inducibility of complete bipartite graphs},
\emph{J. Graph Theory} \textbf{18} (1994), 629--645.

\bibitem{CC} T.-W. Chao, A. Cohen Antonir, A. Li and H.-H. H. Yu,
Edge inducibility via local directed graphs, \arx{2509.24064} (2025).

\bibitem{CL} W. Chen and X. Liu, Exact extremal constructions for the inducibility of blowup graphs, \arx{2606.06202} (2026).

\bibitem{EZL} C. Even-Zohar and N. Linial,
\doi{10.1007/s00373-014-1475-4}{A note on the inducibility of 4-vertex graphs},
\emph{Graphs Combin.} \textbf{31} (2015), 1367--1380.

\bibitem{Exoo} G. Exoo, Dense packings of induced subgraphs,
\emph{Ars Combin.} \textbf{22} (1986), 5--10.

\bibitem{FSW} J. Fox, L. Sauermann and F. Wei,
\doi{10.1002/rsa.21010}{On the inducibility problem for random Cayley graphs of abelian groups with a few deleted vertices},
\emph{Random Structures Algorithms} \textbf{59} (2021), 554--615.

\bibitem{HHN} H. Hatami, J. Hirst and S. Norine,
\doi{10.1016/j.jctb.2014.06.005}{The inducibility of blow-up graphs},
\emph{J. Combin. Theory Ser. B} \textbf{109} (2014), 196--212.

\bibitem{HT} D. Hefetz and M. Tyomkyn,
\doi{10.1016/j.jctb.2018.04.008}{On the inducibility of cycles},
\emph{J. Combin. Theory Ser. B} \textbf{133} (2018), 243--258.

\bibitem{Hirst} J. Hirst, \doi{10.1002/jgt.21733}{The inducibility of graphs on four vertices},
\emph{J. Graph Theory} \textbf{75} (2014), 231--243.

\bibitem{Cycles710}
\href{https://github.com/xliu2022/xliu2022.github.io/tree/433e50109d00ec0b0a675c820e2c442bbcecef34/induced-cycles-7-10}{\emph{Inducibility of cycles of lengths seven through ten}},
flag algebra certificates and verification code, GitHub repository
\texttt{xliu2022/xliu2022.github.io}, commit \texttt{433e501} (2026).

\bibitem{KLL} L. Kang, X. Liu and Y. Lu, The spectral inducibility of graphs, \arx{2605.30821} (2026).

\bibitem{Kielak} B. Kielak,
\href{https://ruj.uj.edu.pl/server/api/core/bitstreams/7b9e5258-9164-4e7b-bd7c-e5cfce31db9d/content}{\emph{Generalizations of Tur\'an-type problems}},
Ph.D. thesis, Jagiellonian University, Krak\'ow, 2023.

\bibitem{KW} A. Kiem and F. Wei, Explicit fractalizers: prime-order Paley graphs and other Cayley graphs,
\arx{2609.33526} (2026).

\bibitem{KNV} D. Kr\'al', S. Norin and J. Volec,
\doi{10.1016/j.jcta.2018.08.003}{A bound on the inducibility of cycles},
\emph{J. Combin. Theory Ser. A} \textbf{161} (2019), 359--363.

\bibitem{LMP} B. Lidick\'y, C. Mattes and F. Pfender,
\doi{10.1002/jgt.22957}{$C_5$ is almost a fractalizer},
\emph{J. Graph Theory} \textbf{104} (2023), 220--244.

\bibitem{LV} B. Lidick\'y and J. Volec,
Solving large SDPs from flag algebra problems, \arx{2610.33850} (2026).

\bibitem{LPSS} H. Liu, O. Pikhurko, M. Sharifzadeh and K. Staden,
\doi{10.1112/jlms.12777}{Stability from graph symmetrisation arguments with applications to inducibility},
\emph{J. Lond. Math. Soc.} \textbf{108} (2023), 1121--1162.

\bibitem{MS} N. Morrison and A. Scott,
\doi{10.1016/j.jctb.2017.03.007}{Maximising the number of induced cycles in a graph},
\emph{J. Combin. Theory Ser. B} \textbf{126} (2017), 24--61.

\bibitem{PST} O. Pikhurko, J. Slia\v can and K. Tyros,
\doi{10.1016/j.jctb.2018.08.001}{Strong forms of stability from flag algebra calculations},
\emph{J. Combin. Theory Ser. B} \textbf{135} (2019), 129--178.

\bibitem{PG} N. Pippenger and M. C. Golumbic,
\doi{10.1016/0095-8956(75)90084-2}{The inducibility of graphs},
\emph{J. Combin. Theory Ser. B} \textbf{19} (1975), 189--203.

\bibitem{Raz} A. A. Razborov,
\doi{10.2178/jsl/1203350785}{Flag algebras}, \emph{J. Symbolic Logic} \textbf{72} (2007), 1239--1282.

\bibitem{WZL} Y. Wang, X. Zhao and M. Lu,
\doi{10.37236/14422}{Edge version of the inducibility via the entropy method},
\emph{Electron. J. Combin.} \textbf{33} (2026), P2.17.

\bibitem{Xu} Y. Xu, Sharp bounds, stability, and arithmetic fluctuations for induced pentagons, \arx{2610.40691} (2026).

\bibitem{Y} R. Yuster,
\doi{10.1016/j.jctb.2018.09.005}{On the exact maximum induced density of almost all graphs and their inducibility},
\emph{J. Combin. Theory Ser. B} \textbf{136} (2019), 81--109.
\end{thebibliography}
\end{document}